\documentclass[11pt]{article}
\usepackage[T1]{fontenc}
\usepackage{lmodern}
\usepackage[a4paper,margin=28mm]{geometry}
\usepackage{amsmath,amssymb,amsthm}
\usepackage{mathrsfs}
\usepackage{microtype}
\usepackage[colorlinks=true,linkcolor=blue,citecolor=blue,urlcolor=blue]{hyperref}

\numberwithin{equation}{section}
\newtheorem{theorem}{Theorem}[section]
\newtheorem{conjecture}[theorem]{Conjecture}
\newtheorem{lemma}[theorem]{Lemma}
\newtheorem{proposition}[theorem]{Proposition}

\newcommand{\CC}{\mathbb C}
\newcommand{\CT}{\mathop{\mathrm{CT}}\limits}

\usepackage{indentfirst}

\title{Proofs of two conjectures on the refined enumeration of half-turn symmetric alternating sign matrices}
\author{Chen Zhang \\[2mm]
{\small Center for Combinatorics, LPMC, Nankai University, Tianjin 300071, PR China}\\
{\small Email address: ch\_enz@163.com}\\[1.2ex]}
\date{\today}

\begin{document}
\maketitle

\begin{abstract}
We prove two conjectures on the enumeration of half-turn symmetric alternating sign matrices according to the position of the $1$ in the first row. By establishing divisibility properties of a common family of bordered determinants, we prove the determinant formulas conjectured by Ishikawa for even and odd orders. We show that these determinants also enumerate the fixed points of an involution on triangular shifted plane partitions, thereby proving the fourth conjecture in the 1986 paper of Mills, Robbins and Rumsey.
\end{abstract}

\noindent\textbf{MSC2020.} Primary 05A15; secondary 05A17, 15A15.

\noindent\textbf{Keywords.} half-turn symmetric alternating sign matrices; triangular shifted plane partitions; refined enumeration; bordered determinants.

\section{Introduction}
An \emph{alternating sign matrix} (ASM) is a square matrix with entries in $\{0,1,-1\}$ whose nonzero entries in each row and column alternate in sign and begin and end with $1$. In 1983, Mills, Robbins and Rumsey~\cite{MillsRobbinsRumsey1983} conjectured a product formula for the number of ASMs. Zeilberger~\cite{Zeilberger1996ASM} proved the conjecture, and Kuperberg~\cite{Kuperberg1996} obtained another proof using the six-vertex model. Kuperberg~\cite{Kuperberg2002} also extended his method to several symmetry classes, including half-turn symmetric ASMs of even order. An ASM $M=(m_{ij})_{n \times n}$ is \emph{half-turn symmetric} if $m_{ij}=m_{n+1-i,n+1-j}$ for $1\le i,j\le n$. Let $\mathrm{ASM}_n$ be the set of ASMs of order $n$, and let $\mathrm{HTASM}_n \subseteq \mathrm{ASM}_n$ be the set of half-turn symmetric ASMs of order $n$.

The first row of an ASM $M$ contains exactly one $1$ and all its other entries are $0$. Let $\sigma(M)$ denote the column index of this $1$. If $M\in\mathrm{HTASM}_n$, then $m_{n,n+1-\sigma(M)}=m_{1,\sigma(M)}=1$. We define the generating polynomials by
\[
 A_n(t)=\sum_{M\in\mathrm{ASM}_n}t^{\sigma(M)-1},\qquad
 H_n(t)=\sum_{M\in\mathrm{HTASM}_n}t^{\sigma(M)-1}.
\]
Thus $A_n(1)=|\mathrm{ASM}_n|$ and $H_n(1)=|\mathrm{HTASM}_n|$. For $M=(m_{ij})\in\mathrm{ASM}_n$, let $M'=(m_{i,n+1-j})$. Then $\sigma(M')=n+1-\sigma(M)$, and $M'\in\mathrm{HTASM}_n$ whenever $M\in\mathrm{HTASM}_n$. Hence
\[
 t^{n-1}A_n(t^{-1})=A_n(t),\qquad
 t^{n-1}H_n(t^{-1})=H_n(t).
\]
For the identity matrix $M=I_n$, we have $M'\in\mathrm{HTASM}_n$ and $\sigma(M')=n+1-\sigma(M)=n$. Thus $M'$ contributes $t^{n-1}$ to both $A_n(t)$ and $H_n(t)$. Since $\sigma(M)\le n$ for every $M\in\mathrm{ASM}_n$, we conclude that $\deg_t A_n(t)=\deg_t H_n(t)=n-1$.

Let $A_n=A_n(1)$ for $n\ge1$. Zeilberger~\cite{Zeilberger1996ASM,Zeilberger1996Refined} proved that
\begin{equation}\label{eq:A}
 A_n = \prod_{i=0}^{n-1}\frac{(3i+1)!}{(n+i)!}, \qquad
 A_n(t) = \frac{A_n}{\binom{3n-2}{n-1}} \sum_{j=0}^{n-1}\binom{n+j-1}{n-1}\binom{2n-j-2}{n-1}t^j. 
\end{equation}
For $n\ge1$, we define
\begin{equation}\label{eq:B}
 B_n(t) := \left(\prod_{i=1}^{n-1}\frac{3i-1}{3i+1}\right)
 \left((3n-2+t)A_n(t)+3t(t-1)\frac{\partial}{\partial t} A_n(t)\right).
\end{equation}
The following formulas for $H_n(t)$ can be derived from the work of Stroganov \cite{Stroganov2004} and Razumov and Stroganov~\cite{RazumovStroganov2006}:
\begin{equation}\label{eq:H}
 H_{2n}(t)=A_n(t)B_n(t),\qquad
 H_{2n+1}(t)=\frac{A_{n+1}(t)B_n(t)+A_n(t)B_{n+1}(t)}3
 \quad(n\ge1).
\end{equation}

Ishikawa~\cite[Conjecture~7.9(ii),(iii)]{Ishikawa} conjectured that $H_{2r}(t)$ and $H_{2r-1}(t)$ can also be expressed as determinants of order $r$ whose entries are given in terms of binomial coefficients, and proved the $t=1$ case in the same paper (see \cite[Theorem~7.11(iii)]{Ishikawa}). We also note that part~(i) of \cite[Conjecture~7.9]{Ishikawa} for vertically symmetric ASMs was proved in \cite{XinZhangPlane} by evaluating Hankel determinants.

Let $C_r^{\mathrm e}(t)=(C_{ij}^{\mathrm e})_{0\le i,j\le r-1}$ be the $r\times r$ matrix whose $(i,j)$-entry is given by
\begin{align*}
 C_{ij}^{\mathrm e}
 &=\left\{2\binom{i+j-2}{2i-j-1}+\binom{i+j-2}{2i-j}\right\}(1+t^2)\\
 &\quad+\left\{2\binom{i+j-2}{2i-j-2}+\binom{i+j-2}{2i-j-1}
       +2\binom{i+j-2}{2i-j}+\binom{i+j-2}{2i-j+1}\right\}t
\end{align*}
if $i+j\ge2$, and $C_{0,0}^{\mathrm e}=1+t$, $C_{0,1}^{\mathrm e}=t$, $C_{1,0}^{\mathrm e}=0$. Let $C_r^{\mathrm o}(t)=(C_{ij}^{\mathrm o})_{0\le i,j\le r-1}$ be the $r\times r$ matrix whose $(i,j)$-entry is given by
\begin{align*}
 C_{ij}^{\mathrm o}
 &=\left\{2\binom{i+j-3}{2i-j-2}+\binom{i+j-3}{2i-j-1}\right\}(1+t^2)\\
 &\quad+\left\{2\binom{i+j-3}{2i-j-3}+\binom{i+j-3}{2i-j-2}
       +2\binom{i+j-3}{2i-j-1}+\binom{i+j-3}{2i-j}\right\}t
\end{align*}
if $i+j\ge3$, and $ C_{0,0}^{\mathrm o}=1$, $C_{1,0}^{\mathrm o}=1+t$, $C_{1,1}^{\mathrm o}=1+t+t^2$, $C_{0,1}^{\mathrm o}=C_{0,2}^{\mathrm o}=C_{2,0}^{\mathrm o}=0$.

\begin{conjecture}[{\cite[Conjecture~7.9(ii),(iii)]{Ishikawa}}]\label{conj:halfturn}
For $r\ge1$, we have
\[
 \det C_r^{\mathrm e}(t)=H_{2r}(t), \qquad
 \det C_r^{\mathrm o}(t)=H_{2r-1}(t).
\]
\end{conjecture}

We prove Conjecture~\ref{conj:halfturn} for arbitrary $t$. The two determinants also enumerate the fixed points of an involution introduced by Mills, Robbins and Rumsey~\cite{MillsRobbinsRumsey1986} in their study of totally symmetric self-complementary plane partitions.

For $n\ge2$, let $\mathcal B_n$ denote the set of \emph{triangular shifted plane partitions}. An element of $\mathcal B_n$ is an integer array $b=(b_{ij})_{1\le i\le j\le n-1}$ whose entries decrease weakly along rows and columns and satisfy $n-i\le b_{ij}\le n$. We use the conventions $b_{0j}=n$ and $b_{in}=n-i$. For $1\le r\le\lfloor n/2\rfloor$, let $\pi_{2r}(b)=b'$ be defined by
\[
 b'_{ij}=\begin{cases}
 \min(b_{i-1,j},b_{i,j-1})+\max(b_{i,j+1},b_{i+1,j})-b_{ij},
   &\mbox{if }j-i=2r-1,\\
 b_{ij}, &\mbox{otherwise}.
 \end{cases}
\]
The maps $\pi_{2r}$ are commuting involutions. Indeed, they change disjoint sets of entries, and each of the four neighbors in the definition of $b'_{ij}$ is fixed by every $\pi_{2r}$. Let
\[
 \rho=\prod_{r=1}^{\lfloor n/2\rfloor}\pi_{2r},\qquad
 \mathcal B_n^\rho=\{b\in\mathcal B_n:\rho(b)=b\},\qquad
 U_1(b)=\sum_{i=1}^{n-1}(b_{ii}-b_{i,i+1}).
\]
Since $b_{ii}\ge b_{i,i+1}\ge b_{i+1,i+1}$ for $1\le i\le n-2$ and $b_{n-1,n-1}\ge b_{n-1,n}=1$, we have
$0\le U_1(b)\le b_{11}-1\le n-1$. 

Ishikawa~\cite[Conjecture~1.1]{Ishikawa} restated the fourth conjecture of Mills, Robbins and Rumsey as follows.

\begin{conjecture}[{\cite[Conjecture~4]{MillsRobbinsRumsey1986}}]\label{conj:mrr-halfturn}
For $n\ge2$ and $0\le k\le n-1$, the number of $b\in\mathcal B_n^\rho$ with $U_1(b)=k$ equals the number of $M\in\mathrm{HTASM}_n$ with $\sigma(M)=k+1$. Equivalently,
\[
 \sum_{b\in\mathcal B_n^\rho}t^{U_1(b)}=H_n(t).
\]
\end{conjecture}

Let
\begin{equation}\label{eq:fixed-polynomial}
 \Phi_n(t)=\sum_{b\in\mathcal B_n^\rho}t^{n-1-U_1(b)}.
\end{equation}
For $n=1$, we take the empty array to be the unique element of $\mathcal B_1^\rho$, so that $\Phi_1(t)=1$. By the reciprocity of $H_n(t)$, Conjecture~\ref{conj:mrr-halfturn} is equivalent to
\begin{equation}\label{eq:mrr-equivalent}
 \Phi_n(t)=H_n(t)\qquad(n\ge2).
\end{equation}

Ishikawa~\cite{Ishikawa} sought to prove \eqref{eq:mrr-equivalent} by constructing a bijection between two classes of domino plane partitions, one enumerated by $\Phi_n(t)$ and the other by the determinants in Conjecture~\ref{conj:halfturn}. However, Ishikawa left the construction of such a bijection open~\cite[Conjecture~6.3]{Ishikawa}. 

By studying the action of $\rho$ on $\mathcal B_n$ directly, we show that the determinant formulas for $H_n(t)$ in Conjecture~\ref{conj:halfturn} also hold for $\Phi_n(t)$. 

\begin{theorem}\label{thm:fixed-determinants}
For $r\ge1$, we have
\[
 \Phi_{2r}(t)=\det C_r^{\mathrm e}(t),\qquad
 \Phi_{2r-1}(t)=\det C_r^{\mathrm o}(t).
\]
\end{theorem}

The rest of this paper is organized as follows. In Section~\ref{sec:proof}, we prove Conjecture~\ref{conj:halfturn} by reducing $\det C_r^{\mathrm e}(t)$ and $\det C_r^{\mathrm o}(t)$ to a common family of bordered determinants. In Section~\ref{sec:planpartition}, we prove Theorem~\ref{thm:fixed-determinants} by expressing $\Phi_n(t)$ as a signed sum over $\mathcal B_n$. Combining Theorem~\ref{thm:fixed-determinants} with Conjecture~\ref{conj:halfturn}, we obtain \eqref{eq:mrr-equivalent} and hence prove Conjecture~\ref{conj:mrr-halfturn}.

\section{Proof of Conjecture~\ref{conj:halfturn}}\label{sec:proof}

We shall prove that $H_{2r}(t)\mid\det C_r^{\mathrm e}(t)$ and $H_{2r-1}(t)\mid\det C_r^{\mathrm o}(t)$. Then Conjecture~\ref{conj:halfturn} is established by the degree bounds and Ishikawa's evaluations at $t=1$.

\subsection{Reduction to a bordered determinant}\label{sec:border}

Let $d=r-1\ge1$ and let $t$ be an indeterminate. We define
\begin{equation}\label{eq:variables}
 u=t+t^{-1},\qquad R(x)=1-ux+x^2,\qquad
 p(x)=\frac{x}{1+x},\qquad q(x)=\frac{x^2}{1+x}.
\end{equation}
For a formal power series $F(x)$, let $[x^k]F$ denote the coefficient of $x^k$ in $F$. In particular, $[x^k]F=0$ for $k<0$. For $\eta\in\{0,1\}$ and $0\le i,j\le d-1$, we have
\begin{equation}\label{eq:entries}
 [x^{2i-j+1+\eta}](1+2x)(1+x)^{i+j-1+\eta}R(-x)
 =\begin{cases}
 t^{-1}C^{\mathrm o}_{i+1,j+1},&\mbox{if } \eta=0,\\
 t^{-1}C^{\mathrm e}_{i+1,j+1},&\mbox{if } \eta=1.
 \end{cases}
\end{equation}
For $i+j+\eta\ge1$, \eqref{eq:entries} follows from the binomial theorem. When $i=j=\eta=0$, the expansion $(1+x)^{-1} = 1-x+o(x)$ yields $[x](1+2x)(1+x)^{-1}R(-x)=u+1=t^{-1}C^{\mathrm o}_{1,1}$.

We shall recover \eqref{eq:entries} from a larger determinant in which a change of basis reveals the factors in \eqref{eq:H}. In what follows, we always set 
\begin{equation}\label{eq:mell}
m=d+\eta, \qquad \ell = d + m =2d+\eta, \qquad \text{with } \eta \in \{0,1\}. 
\end{equation}

We define the column vector $[F]_\ell$ and the complex vector space $\mathcal P_m$ by
\[
 [F]_\ell=\bigl([x^k]F\bigr)_{0\le k\le\ell-1},\qquad
 \mathcal P_m=\{P(x)\in\CC[x]: P(x)=x^{2m}P(x^{-1})\}.
\]
For $P\in\mathcal P_m$, we have $[x^{2m-j}]P=[x^j]P$ for $0\le j\le m$, so the coefficients of $1, x, \dots, x^m$ determine $P$ uniquely. For $0\le j\le m$, let
\begin{equation}\label{eq:basis}
 P_j(x)=x^j(1-x)^{2m-2j}.
\end{equation}
The polynomials $P_0,\ldots,P_m$ form a basis of $\mathcal P_m$ since $P_j(x)\equiv x^j\pmod{x^{j+1}}$. By \eqref{eq:variables} and \eqref{eq:basis}, we have
\begin{equation}\label{eq:normalized-basis}
 t^{-m}P_j(t)=(u-2)^{m-j}.
\end{equation}
For $P\in\mathcal P_m$ and $0\le i\le d-1$, we define the column vectors
\begin{equation}\label{eq:columns}
 \boldsymbol a(P)=
 \begin{pmatrix}t^{-m}P(t)\\ \bigl[(1+x)^{-d}P(p(x))\bigr]_\ell\end{pmatrix},
 \qquad
 \boldsymbol b_i=
 \begin{pmatrix}0\\ \bigl[R(-x)R(p(x))q(x)^i\bigr]_\ell\end{pmatrix}.
\end{equation}
For $P=\sum_{j=0}^m a_jP_j$, \eqref{eq:normalized-basis} yields $t^{-m}P(t)=\sum_{j=0}^m a_j(u-2)^{m-j}\in\CC[u]$. Since $a_0=P(0)=[x^{2m}]P$, we have $\deg_u(t^{-m}P(t))=m$ if $\deg_x P=2m$. Thus all entries of $\boldsymbol a(P)$ and $\boldsymbol b_i$ belong to $\CC[u]$. We define the matrix of order $\ell+1$ by
\begin{equation}\label{eq:border}
 \Delta_{d,m}=\bigl(\boldsymbol a(P_0),\ldots,\boldsymbol a(P_m),\boldsymbol b_0,\ldots,\boldsymbol b_{d-1}\bigr).
\end{equation}
We regard $\det\Delta_{d,m}$ as a bordered determinant, with row $0$ and column $m$ forming the border.

\begin{lemma}\label{lem:reduction}
For $d\ge1$ and $u=t+t^{-1}$,
\begin{equation}\label{eq:reduction}
 \begin{aligned}
  \det C_{d+1}^{\mathrm o}(t)&=(-1)^d t^d\det \Delta_{d,d},\\
  \det C_{d+1}^{\mathrm e}(t)&=(-1)^{d+1}(1+t)t^d\det \Delta_{d,d+1}.
 \end{aligned}
\end{equation}
Moreover, $\deg_u(\det \Delta_{d,m})\le d$ for $m\in\{d,d+1\}$.
\end{lemma}

\begin{proof}
Let $\xi=x(1+x)$, and let $U=(U_{ij})_{0\le i,j\le\ell-1}$ and $V=(V_{ij})_{0\le i,j\le\ell}$ be the matrices with entries
\[
 U_{ij}=[x^{i-j}]\frac{(1+2x)(1+x)^{d+2m-i-1}}{1-(u-2)\xi}, \quad
 V_{ij}=
 \begin{cases}
  1,&\mbox{if }i=j, \\
  2-u,&\mbox{if }i=j+1 \text{ and } 0\le j\le m-1,\\
  0,&\mbox{otherwise},
 \end{cases}
\]
respectively. In particular, $U_{ij}=0$ for $i<j$ and $U_{ii}=1$. Clearly $\det U = \det V = 1$.  

For $\eta \in \{0,1\}$, let $\widehat C_\eta$ be the $d\times d$ matrix whose $(i,j)$-entry is the coefficient on the left-hand side of \eqref{eq:entries}. Expanding $\det C_{d+1}^{\mathrm o}(t)$ along its first row and $\det C_{d+1}^{\mathrm e}(t)$ along its first column, we obtain 
\[
 \det C_{d+1}^{\mathrm o}(t)=t^d\det\widehat C_0,\qquad
 \det C_{d+1}^{\mathrm e}(t)=(1+t)t^d\det\widehat C_1.
\]
To prove \eqref{eq:reduction}, it suffices to show that $\det \Delta_{d,m} =(-1)^m\det\widehat C_\eta$, where $m = d+\eta$.

Let $\delta_{ij}$ denote the Kronecker delta and let $J_d=(\delta_{i+j,d-1})_{0\le i,j\le d-1}$. We shall show that
\begin{equation}\label{eq:reduced-columns}
 \widetilde\Delta:=
 \begin{pmatrix}1&0\\0&U\end{pmatrix}
 \Delta_{d,m}V
 =
 \begin{pmatrix}
  0&1&0\\
  I_m&*&*\\
  0&*&J_d\widehat C_\eta^TJ_d
 \end{pmatrix}.
\end{equation}
By \eqref{eq:variables} and \eqref{eq:basis},
\[
 (1+x)^{-d}P_j(p(x))=\frac{\xi^j}{(1+x)^{d+2m}},\quad
 R(p(x))=\frac{1-(u-2)\xi}{(1+x)^2}.
\]
For $0\le j\le m-1$, it follows from \eqref{eq:normalized-basis} and \eqref{eq:columns} that column $j$ of $\Delta_{d,m}V$ is
\[
 \boldsymbol a(P_j)-(u-2)\boldsymbol a(P_{j+1})
 =\begin{pmatrix}
  0\\[2pt]
  \displaystyle\left[\frac{\xi^j(1-(u-2)\xi)}{(1+x)^{d+2m}}\right]_\ell
 \end{pmatrix}.
\]
Right multiplication by $V$ leaves the last $d+1$ columns of $\Delta_{d,m}$ unchanged, so $\widetilde\Delta_{0j}=(\Delta_{d,m}V)_{0j}=\delta_{mj}$ for $0\le j\le\ell$.

For any formal power series $F(x)$ and $0\le k\le\ell-1$, the definition of $U$ and the Cauchy product formula yield
\begin{equation}\label{eq:U-action}
 \bigl(U[F]_\ell\bigr)_k
 =\sum_{i=0}^k U_{ki}[x^i]F(x)
 =[x^k]\frac{(1+2x)(1+x)^{d+2m-k-1}}{1-(u-2)\xi}F(x).
\end{equation}
For $0\le j\le m-1$, we take $F(x)=\xi^j(1-(u-2)\xi)/(1+x)^{d+2m}$ to obtain
\[
 \widetilde\Delta_{k+1,j}
 =[x^k]\frac{(1+2x)\xi^j}{(1+x)^{k+1}}
 =[x^{k-j}]\frac{1+2x}{(1+x)^{k+1-j}}
 =\delta_{kj},
\]
where the last equality is clear for $k\le j$. For $h=k-j>0$, we have
\[
 [x^h]\frac{1+2x}{(1+x)^{h+1}}
 =(-1)^h\left(\binom{2h}{h}-2\binom{2h-1}{h-1}\right)=0.
\]

It remains to determine the lower right block of $\widetilde\Delta$. For $0\le i\le d-1$, column $\ell-i$ of $\Delta_{d,m}V$ is $\boldsymbol b_{d-1-i}$, whose last $\ell$ entries form the vector $[F]_\ell$ with $F(x)=R(-x)R(p(x))q(x)^{d-1-i}$. For $0\le j\le d-1$, we take $k=\ell-1-j$ in \eqref{eq:U-action} to obtain
\begin{align*}
 \widetilde\Delta_{\ell-j,\ell-i}
 &=[x^{\ell-1-j}](1+2x)(1+x)^{m+j-2}R(-x)q(x)^{d-1-i}\\
 &=[x^{2i-j+1+\eta}](1+2x)(1+x)^{i+j-1+\eta}R(-x)
 =(\widehat C_\eta)_{ij},
\end{align*}
where the second equality follows from \eqref{eq:variables} and $\ell=2d+\eta$. Thus the lower right block is $J_d\widehat C_\eta^T J_d$. This proves \eqref{eq:reduced-columns}.

Since $\det U=\det V=1$ and $J_d^2=I_d$, expanding $\det\widetilde\Delta$ along its first row yields
\[
 \det \Delta_{d,m}=\det\widetilde\Delta
 =(-1)^m\det(J_d\widehat C_\eta^T J_d)
 =(-1)^m\det\widehat C_\eta.
\]
Each entry of $\widehat C_\eta$ has degree at most $1$ in $u$, so $\deg_u(\det \Delta_{d,m})\le d$. This completes the proof.
\end{proof}

\subsection{Divisibility of the bordered determinants}\label{sec:divisibility}

We shall need the following congruences.

\begin{lemma}\label{lem:transform}
For $n\ge1$, let $A_n(x)$, $B_n(x)$, $H_{2n+1}(x)$, and $p(x)$ be as in \eqref{eq:A}, \eqref{eq:B}, \eqref{eq:H} and \eqref{eq:variables}, respectively. Then
\begin{align}
 A_n(p(x))&\equiv(1+x)^n A_n(-x)\pmod{x^{2n-1}},\label{eq:transform-A}\\
 B_n(p(x))&\equiv(1+x)^{n-1} B_n(-x)\pmod{x^{2n-1}},\label{eq:transform-B}\\
 H_{2n+1}(p(x))&\equiv(1+x)^{2n}H_{2n+1}(-x)\pmod{x^{2n}}.\label{eq:transform-H}
\end{align}
\end{lemma}

\begin{proof}
To prove \eqref{eq:transform-A}, it suffices to compare the coefficients of $x^k$ in $(1+x)^{-n}A_n(p(x))$ and $A_n(-x)$ for $0\le k\le 2n-2$. Let $\alpha_n=A_n/\binom{3n-2}{n-1}$. For $0\le j\le k$, we have
\[
 \binom{n+j-1}{n-1}[x^{k-j}](1+x)^{-n-j}
 =(-1)^{k-j}\binom{n+k-1}{n-1}\binom{k}{j}.
\]
By \eqref{eq:A} and \eqref{eq:variables}, we obtain
\[
 \frac{1}{\alpha_n}[x^k]\frac{A_n(p(x))}{(1+x)^n}
 =(-1)^k\binom{n+k-1}{n-1}
   \sum_{j=0}^{\min\{k,n-1\}}(-1)^j\binom{k}{j}\binom{2n-2-j}{n-1}.
\]
For $0\le k\le n-1$, the upper limit of the sum is $k$. For $n\le k\le 2n-2$, we may extend the sum to $j=k$ since $\binom{2n-2-j}{n-1}=0$ for $n\le j\le k$. In both cases, the binomial theorem yields
\begin{align*}
 \sum_{j=0}^k(-1)^j\binom{k}{j}\binom{2n-2-j}{n-1}
 &=[y^{n-1}](1+y)^{2n-2}\left(1-\frac{1}{1+y}\right)^k\\
 &=[y^{n-1-k}](1+y)^{2n-2-k}
 =\binom{2n-2-k}{n-1}.
\end{align*}
For $0\le k\le n-1$, we obtain $[x^k](1+x)^{-n}A_n(p(x))=[x^k]A_n(-x)$ by \eqref{eq:A}. For $n\le k\le 2n-2$, both coefficients vanish. This proves \eqref{eq:transform-A}.

To prove \eqref{eq:transform-B} and \eqref{eq:transform-H}, we define
\[
 D_n(x)=A_n(p(x))-(1+x)^n A_n(-x),\qquad
 E_n(x)=B_n(p(x))-(1+x)^{n-1}B_n(-x).
\]
By \eqref{eq:transform-A}, $x^{2n-1}\mid D_n(x)$. We may write $D_n(x)=x^{2n-1}F(x)$ for some formal power series $F(x)$. Then
\[
 x\frac{\partial D_n(x)}{\partial x}
 =(2n-1)D_n(x)+x^{2n}\frac{\partial F(x)}{\partial x}
 \equiv (2n-1)D_n(x)\pmod{x^{2n}}.
\]
Using \eqref{eq:B} and the identity $p(x)(p(x)-1)=-x\,\partial p(x)/\partial x$, we obtain
\begin{equation}\label{eq:DE-relation}
 E_n(x)=\beta_n\left((3n-2+p(x))D_n(x)-3x\frac{\partial D_n(x)}{\partial x}\right)
 \equiv -(3n-1)\beta_nD_n(x)\pmod{x^{2n}},
\end{equation}
where $\beta_n=\prod_{i=1}^{n-1}(3i-1)/(3i+1)$. In particular, $x^{2n-1}\mid E_n(x)$, which proves \eqref{eq:transform-B}.

It remains to prove \eqref{eq:transform-H}. By \eqref{eq:transform-A} and \eqref{eq:transform-B},
\begin{align*}
 3(1+x)^{2n}H_{2n+1}(-x)
 \equiv{}& A_{n+1}(p(x))(1+x)^{n-1}B_n(-x)\\
 &+B_{n+1}(p(x))(1+x)^n A_n(-x)\pmod{x^{2n+1}}.
\end{align*}
Thus, 
\begin{align*}
 &3\bigl(H_{2n+1}(p(x))-(1+x)^{2n}H_{2n+1}(-x)\bigr)  \\
 &\qquad \equiv A_{n+1}(p(x))E_n(x)+B_{n+1}(p(x))D_n(x)\pmod{x^{2n+1}}\\
 &\qquad \equiv\bigl(B_{n+1}(p(x))-(3n-1)\beta_n A_{n+1}(p(x))\bigr)D_n(x)\pmod{x^{2n}}\\
 &\qquad \equiv\bigl(B_{n+1}(0)-(3n-1)\beta_n A_{n+1}(0)\bigr)D_n(x)\pmod{x^{2n}},
\end{align*}
where the second congruence follows from \eqref{eq:DE-relation}. For the last congruence, we use $p(0)=0$, $x^{2n-1}\mid D_n(x)$, and the following observation. If a formal power series $G(x)$ is divisible by $x^k$ for some integer $k\ge0$, then for any formal power series $F(x)$,
\[
 F(x)G(x)\equiv F(0)G(x)\pmod{x^{k+1}}.
\]
Indeed, $x\mid F(x)-F(0)$, so $x^{k+1}\mid (F(x)-F(0))G(x)$. Then \eqref{eq:transform-H} follows from $B_{n+1}(0)=(3n+1)\beta_{n+1}A_{n+1}(0)=(3n-1)\beta_n A_{n+1}(0)$.
\end{proof}

Let $Q_0, \ldots,Q_m$ be a basis of $\mathcal P_m$ and let $\Gamma=(\gamma_{ij})_{0\le i,j\le m}$ be defined by $Q_j=\sum_{i=0}^m\gamma_{ij}P_i$. For a $d\times(m+1)$ matrix $L=(L_{ij})$ over $\CC[u]$, we define
\[
 \boldsymbol c_j=\boldsymbol a(Q_j)-\sum_{i=0}^{d-1}L_{ij}\boldsymbol b_i\qquad(0\le j\le m).
\]
By the linearity of $\boldsymbol a$ and \eqref{eq:border}, we have
\[
 \Delta_{d,m}\begin{pmatrix}\Gamma&0\\-L&I_d\end{pmatrix}
 =\bigl(\boldsymbol c_0,\ldots,\boldsymbol c_m,\boldsymbol b_0,\ldots,\boldsymbol b_{d-1}\bigr).
\]
Since $\det\Gamma$ is a nonzero constant, we may extract factors of $\det \Delta_{d,m}$ from the columns $\boldsymbol c_j$. For both $m=d$ and $m=d+1$, we use symmetric polynomials in $-x$ and $p(x)$. By the fundamental theorem of symmetric polynomials (see \cite{CoxLittleOShea} for details), every symmetric polynomial in two variables is a polynomial in their sum and product. Here we have $-x+p(x)=(-x)p(x)=-q(x)$ by \eqref{eq:variables}.

\begin{proposition}\label{prop:factors}
Let $H_n(t)$ and $\Delta_{d,m}$ be as in \eqref{eq:H} and \eqref{eq:border}, respectively. For $d\ge1$ and $u=t+t^{-1}$, the following divisibilities hold in $\CC[u]$:
\begin{equation}\label{eq:factors}
 t^{-d} H_{2d+1}(t) \mid \det \Delta_{d,d},\qquad
(1+t)^{-1} t^{-d} H_{2d+2}(t) \mid \det \Delta_{d,d+1}.
\end{equation}
\end{proposition}

\begin{proof}
We first consider the first divisibility. Since $H_{2d+1}\in\mathcal P_d$, we may choose $Q_0=H_{2d+1}$. By \eqref{eq:columns}, the first entry of $\boldsymbol c_0$ is $t^{-d}H_{2d+1}(t)$. To prove the first divisibility in \eqref{eq:factors}, it suffices to choose $L_{i0}$ such that the last $2d$ entries of $\boldsymbol c_0$ vanish.

Let $\zeta_i\in\CC[u]$ be defined by
\[
 \frac{(1-p(x))^dH_{2d+1}(p(x))+(1+x)^dH_{2d+1}(-x)}
      {2R(-x)R(p(x))}
 =\sum_{i\ge0}\zeta_i q(x)^i.
\]
Both numerator and denominator are symmetric in $p(x)$ and $-x$, and the denominator has constant term $2$. By \eqref{eq:transform-H} and the identity $1-p(x)=(1+x)^{-1}$, the two summands in the numerator are congruent modulo $x^{2d}$. Since $q(x)^d=x^{2d}(1+x)^{-d}$, we may truncate the series at $i=d-1$ to obtain
\[
 (1+x)^{-d}H_{2d+1}(p(x))
 \equiv R(-x)R(p(x))\sum_{i=0}^{d-1}\zeta_i q(x)^i\pmod{x^{2d}}.
\]
Let $L_{i0}=\zeta_i$ for $0\le i\le d-1$. Then
\[
 \boldsymbol c_0
 =\boldsymbol a(H_{2d+1})-\sum_{i=0}^{d-1}\zeta_i\boldsymbol b_i
 =\bigl(t^{-d}H_{2d+1}(t),0,\ldots,0\bigr)^T.
\]
This proves the first divisibility in \eqref{eq:factors}.

Now we consider the second divisibility. Since $\ell=2d+1$ and $[x^{2d}]q(x)^d=1$, we can no longer discard the term in $q(x)^d$. Recall $\deg_t A_n(t)=\deg_t H_n(t)=n-1$. By \eqref{eq:H}, $B_{d+1}(t)=H_{2d+2}(t)/A_{d+1}(t)$, so $B_{d+1}(t)$ is reciprocal of degree $(2d+1)-d=d+1$.

For $G(x)\in\{A_{d+1}(x),B_{d+1}(x)\}$, let $k=\deg_x G(x)=2s+\epsilon$ with $\epsilon\in\{0,1\}$ and $s\in\mathbb Z_{\ge0}$. Define
\begin{equation}\label{eq:squares}
 P_G(x)=(1-x+x^2)^{d+1-k}G(x)^2,\qquad
 f_G(u)=t^{-s}(1+t)^{-\epsilon} G(t).
\end{equation}
By reciprocity, $P_G\in\mathcal P_{d+1}$. If $\epsilon=1$, then $G(-1)=0$. Thus $(1+x)^{-\epsilon}G(x)\in\mathcal P_s$, and \eqref{eq:normalized-basis} with $m=s$ implies that $f_G(u)\in\CC[u]$.

We use the subscripts $A$ and $B$ for the two choices of $G$. As $d$ and $d+1$ have opposite parity, \eqref{eq:squares} and \eqref{eq:H} yield
\[
 f_A(u)f_B(u)=(1+t)^{-1} t^{-d}  A_{d+1}(t)B_{d+1}(t) = (1+t)^{-1} t^{-d} H_{2d+2}(t).
\]
Since $1-x+x^2$ has simple roots, $P_A(x)=(1-x+x^2)A_{d+1}(x)^2$ cannot be a constant multiple of $P_B(x)=B_{d+1}(x)^2$. Thus we may take $Q_0=P_A$ and $Q_1=P_B$. It suffices to choose $L_{i0}$ and $L_{i1}$ such that $f_A(u)$ divides every entry of $\boldsymbol c_0$ and $f_B(u)$ divides every entry of $\boldsymbol c_1$. To determine these coefficients, we shall express $\boldsymbol a(P_G)$ modulo $f_G(u)$ as a linear combination of $\boldsymbol b_0,\ldots,\boldsymbol b_{d-1}$.

By \eqref{eq:squares}, the first entry of $\boldsymbol a(P_G)$ is $t^{-d-1}P_G(t)=(u-1)^{d+1-k}(u+2)^\epsilon f_G(u)^2$. For the last $\ell$ entries, we observe that $G(x)-x^s(1+x)^\epsilon f_G(u)$ vanishes at $x=t$ by definition and at $x=t^{-1}$ by reciprocity. Since $R(x)= 1 -ux + x^2=(x-t)(x-t^{-1})$ is monic, we have
\begin{equation}\label{eq:reciprocal}
 G(x)=R(x)S_G(x)+x^s(1+x)^\epsilon f_G(u),
\end{equation}
where $S_G(x)\in\CC[u][x]$ is zero or has degree at most $k-2$ in $x$.

By \eqref{eq:transform-A} and \eqref{eq:transform-B}, we have $G(p(x))\equiv(1+x)^{\ell-k}G(-x)\pmod{x^\ell}$. Using $1-p(x)+p(x)^2=(1+q(x))/(1+x)$ and \eqref{eq:reciprocal}, we obtain
\begin{align*}
 \bigl[(1+x)^{-d}P_G(p(x))\bigr]_\ell
 &=\bigl[(1+q(x))^{d+1-k}G(p(x))G(-x)\bigr]_\ell\\
 &\equiv\bigl[R(-x)R(p(x))(1+q(x))^{d+1-k}S_G(p(x))S_G(-x)\bigr]_\ell\pmod{f_G(u)}.
\end{align*}

By symmetry in $-x$ and $p(x)$, there is a polynomial $F_G(y)\in\CC[u][y]$ such that
\[
 F_G(q(x))=(1+q(x))^{d+1-k}S_G(p(x))S_G(-x).
\]
If $S_G=0$, then $F_G=0$. Otherwise, the bound $\deg_x S_G\le k-2$ implies that the denominator of $F_G(q(x))$ divides $(1+x)^{d-1}$. Since $q(x)$ has a simple pole at $x=-1$, every nonzero $F_G$ has degree at most $d-1$ in $y$. For $0\le i\le d-1$, let
\[
 L_{i0}=[y^i]F_A(y),\qquad L_{i1}=[y^i]F_B(y).
\]
By \eqref{eq:columns} and the definition of $\boldsymbol c_j$, we have
\[
 \boldsymbol c_0\equiv\boldsymbol 0\pmod{f_A(u)},\qquad
 \boldsymbol c_1\equiv\boldsymbol 0\pmod{f_B(u)}.
\]
Hence $f_A(u)f_B(u)\mid\det\Delta_{d,d+1}$, which proves the second divisibility in \eqref{eq:factors}.
\end{proof}

\begin{proof}[Proof of Conjecture~\ref{conj:halfturn}]
For $r=1$, we have $\det C_1^{\mathrm e}(t)=1+t=H_2(t)$ and $\det C_1^{\mathrm o}(t)=1=H_1(t)$. Let $r\ge2$ and $d=r-1$. By reciprocity, $H_{2d+1}(x)$ and $H_{2d+2}(x)/(1+x)$ both belong to $\mathcal P_d$ and have degree $2d$. Hence \eqref{eq:normalized-basis} with $m=d$ yields
\[
 \deg_u\bigl(t^{-d}H_{2d+1}(t)\bigr)=\deg_u\bigl((1+t)^{-1}t^{-d}H_{2d+2}(t)\bigr)=d.
\]
By Lemma~\ref{lem:reduction}, $\det\Delta_{d,d}$ and $\det\Delta_{d,d+1}$ have degree at most $d$ in $u$. Thus each determinant is a constant multiple of the corresponding divisor in \eqref{eq:factors}. By \eqref{eq:reduction}, there exist $c_{\mathrm e},c_{\mathrm o}\in\CC$ such that
\[
 \det C_r^{\mathrm e}(t)=c_{\mathrm e}H_{2r}(t),\qquad
 \det C_r^{\mathrm o}(t)=c_{\mathrm o}H_{2r-1}(t).
\]
By Ishikawa's evaluations at $t=1$, we obtain $(c_{\mathrm e}-1)H_{2r}(1)= (c_{\mathrm o}-1)H_{2r-1}(1)=0$. Hence $c_{\mathrm e}=c_{\mathrm o}=1$ since $H_n(1)>0$. This completes the proof.
\end{proof}

\section{Proofs of Theorem~\ref{thm:fixed-determinants} and Conjecture~\ref{conj:mrr-halfturn}}\label{sec:planpartition}

We begin the proof of Theorem~\ref{thm:fixed-determinants} with an observation of Mills, Robbins and Rumsey~\cite[p.~285]{MillsRobbinsRumsey1986}. Let $n\ge2$ and $b\in\mathcal B_n$. Once the entries $b_{ij}$ with $j-i$ even are specified, $\rho(b)=b$ if and only if each remaining entry is the midpoint of its interval of admissible values.

For integers $L\le R$, the alternating sum $\sum_{j=L}^R(-1)^j$ vanishes precisely when $[L,R]$ has no integer midpoint. In Lemma~\ref{lem:mrr-signed}, we use this fact to express the polynomial $\Phi_n(t)$ in \eqref{eq:fixed-polynomial} as a signed sum over $\mathcal B_n$.

To describe the action of $\rho$, we read each diagonal $j-i=k-1$ of $b$ from bottom to top. For $k\ge1$, let $\lambda^{(k)}$ be the partition defined by
\begin{equation}\label{eq:diagonal-shapes}
 \lambda_i^{(k)}=
 \begin{cases}
 n-b_{n+1-i-k,n-i},&\mbox{if } i+k\le n,\\
 0,&\mbox{if } i+k>n.
 \end{cases}
\end{equation}
The defining inequalities for $\mathcal B_n$ are equivalent to
\begin{equation}\label{eq:diagonal-interlacing}
 \lambda_i^{(k)}\ge\lambda_i^{(k+1)}\ge\lambda_{i+1}^{(k)},\qquad
 \lambda_i^{(k)}\le\max\{n+1-i-k,0\}.
\end{equation}
In particular, $\lambda^{(k)}$ is empty for $k\ge n$. Let $N_k=|\lambda^{(k)}|-|\lambda^{(k+1)}|$ for $k\ge1$ and let $\chi$ be $1$ if $\lambda_1^{(1)}=n-1$ and $0$ otherwise. By \eqref{eq:diagonal-shapes} and $b_{n-1,n}=1$, we have
\[
 N_1=\sum_{i=1}^{n-1}(n-b_{ii})-\sum_{i=1}^{n-2}(n-b_{i,i+1})=n-1-U_1(b).
\]

\begin{lemma}\label{lem:mrr-signed}
For an indeterminate $z$, we have
\begin{equation}\label{eq:mrr-signed}
 \Phi_n(z^2)=\sum_{b\in\mathcal B_n}
 (-1)^{\sum_{i\ge1}(\lambda_{2i}^{(1)}+N_{2i})}
 z^{N_1+N_2+\chi}.
\end{equation}
\end{lemma}

\begin{proof}
We group the arrays $b\in\mathcal B_n$ according to the partitions $\lambda^{(k)}$ with $k$ odd. It suffices to show that each group contributes equally to both sides of \eqref{eq:mrr-signed}.

We first show that each group contains at most one fixed point of $\rho$. For each even $k$ with $2\le k\le n$, let $\lambda_0^{(k+1)}=n-k$. By \eqref{eq:diagonal-interlacing}, the parts of $\lambda^{(k)}$ satisfy
\begin{equation}\label{eq:part-interval}
 L_i:=\max\{\lambda_i^{(k+1)},\lambda_{i+1}^{(k-1)}\}
 \le\lambda_i^{(k)}\le
 \min\{\lambda_i^{(k-1)},\lambda_{i-1}^{(k+1)}\}=:R_i\qquad(i\ge1).
\end{equation}
Conversely, \eqref{eq:part-interval} implies $\lambda_i^{(k)}\ge\lambda_i^{(k+1)}\ge\lambda_{i+1}^{(k)}$ and $\lambda_i^{(k)}\le\lambda_{i-1}^{(k+1)}\le\max\{n+1-i-k,0\}$. Since $L_i$ and $R_i$ depend only on the fixed partitions, we may choose the parts $\lambda_i^{(k)}$ independently for all $i$ and even $k$.

For $k=2r$, it follows from the definition of $\pi_{2r}$ and \eqref{eq:diagonal-shapes} that applying $\pi_{2r}$ to $b$ replaces $\lambda_i^{(k)}$ by $L_i+R_i-\lambda_i^{(k)}$. Thus the group contains a unique fixed point of $\rho$ if every interval in \eqref{eq:part-interval} has an integer midpoint, and none otherwise.

We next sum the signs in \eqref{eq:mrr-signed} over the group. Both $\chi$ and $N_1+N_2=|\lambda^{(1)}|-|\lambda^{(3)}|$ are fixed. By \eqref{eq:part-interval}, the sum over $\lambda^{(k)}$ for even $k$ factors as
\[
 \sum_{\lambda^{(k)}}(-1)^{N_k}
 =\prod_{i\ge1}\sum_{j=L_i}^{R_i}(-1)^{j-\lambda_i^{(k+1)}}.
\]

If some interval $[L_i, R_i]$ has no integer midpoint, the corresponding alternating sum vanishes, so the group contributes $0$ to both sides. If all midpoints are integers, the product equals $(-1)^{\sum_{i\ge1}(L_i-\lambda_i^{(k+1)})}$. By \eqref{eq:part-interval},
\[
 L_i+R_{i+1}=\lambda_{i+1}^{(k-1)}+\lambda_i^{(k+1)}.
\]
Since $L_{2i}\equiv R_{2i}\pmod2$, we obtain
\[
 (L_{2i-1}-\lambda_{2i-1}^{(k+1)})+(L_{2i}-\lambda_{2i}^{(k+1)})
 \equiv\lambda_{2i}^{(k-1)}-\lambda_{2i}^{(k+1)}\pmod2.
\]
For each $i$, the sum of the differences on the right over even $k$ telescopes to $\lambda_{2i}^{(1)}$. Thus the product of the signs over even $k$ cancels the factor $(-1)^{\sum_{i\ge1}\lambda_{2i}^{(1)}}$ in \eqref{eq:mrr-signed}.

Finally, we show that $N_1+N_2+\chi=2N_1$ at every fixed point of $\rho$. For $k=2$, we have $R_1=\min\{\lambda_1^{(1)},n-2\}=\lambda_1^{(1)}-\chi$. At the fixed point,
\[
 2|\lambda^{(2)}|=R_1+\sum_{i\ge1}(L_i+R_{i+1})
 =\lambda_1^{(1)}-\chi+\sum_{i\ge1}(\lambda_{i+1}^{(1)}+\lambda_i^{(3)})
 =|\lambda^{(1)}|+|\lambda^{(3)}|-\chi.
\]
Thus $N_1=|\lambda^{(1)}|-|\lambda^{(2)}|=|\lambda^{(2)}|-|\lambda^{(3)}|+\chi=N_2+\chi$.

Let $b^*$ denote the unique fixed point in the group. Since the signs sum to $1$ and $N_1+N_2+\chi$ is constant, the group contributes
\[
 z^{N_1(b^*)+N_2(b^*)+\chi(b^*)}
 =z^{2N_1(b^*)}
 =(z^2)^{n-1-U_1(b^*)}
\]
to the right-hand side of \eqref{eq:mrr-signed}. This is precisely the contribution of $b^*$ to $\Phi_n(z^2)$. Thus each group contributes equally to both sides of \eqref{eq:mrr-signed}.
\end{proof}

To evaluate \eqref{eq:mrr-signed}, let $c_j^{(k)}$ be the length of column $n-j$ of $\lambda^{(k)}$ for $1\le k\le n$ and $0\le j\le n-1$. In terms of the weakly increasing sequences $c^{(k)}=(c_0^{(k)},\ldots,c_{n-1}^{(k)})$, the conditions in \eqref{eq:diagonal-interlacing} become
\begin{equation}\label{eq:column-lengths}
 c_j^{(k)}=0\quad(0\le j<k\le n),\qquad
 c_j^{(k)}-c_j^{(k+1)}\in\{0,1\}\quad(1\le k\le n-1),
\end{equation}
where the second condition holds because the inequalities $\lambda_i^{(k)}\ge\lambda_i^{(k+1)}\ge\lambda_{i+1}^{(k)}$ in \eqref{eq:diagonal-interlacing} imply that $\lambda^{(k)}\setminus\lambda^{(k+1)}$ contains at most one cell in each column. The bound on $\lambda_i^{(k)}$ reads $c_j^{(k)}\le\max\{j-k+1,0\}$. For $j\ge k$, this follows by summing the differences in \eqref{eq:column-lengths} from $k$ to $j$, since $c_j^{(j+1)}=0$.

To count the cells in even rows of $\lambda^{(1)}$, let $h=(h_0,\ldots,h_{n-1})$ with $h_j=\lceil c_j^{(1)}/2\rceil$ and let $c^{(0)}=2h$. Then $c_j^{(0)}$ is the unique even integer with $c_j^{(0)}-c_j^{(1)}\in\{0,1\}$. For $c=(c_0,\ldots,c_{n-1})$, let $|c|=\sum_{j=0}^{n-1} c_j$. With $N_0=|c^{(0)}|-|c^{(1)}|$, we have
\[
 \chi=h_1,\qquad
 \sum_{i\ge1}\lambda_{2i}^{(1)}=\sum_{j=0}^{n-1}\lfloor c_j^{(1)}/2\rfloor=|h|-N_0.
\]

We shall use the following lemma to sum over $c^{(k+1)}$ for fixed $c^{(k)}$.

\begin{lemma}\label{lem:column-recurrence}
Let $w_0,\ldots,w_{n-1}$ be indeterminates. For $0\le k\le i\le n-1$, let $\psi_i^{(k)}(x)=\prod_{s=k}^i(1+w_sx)$, with $\psi_i^{(i+1)}(x)=1$. For $0\le k\le n-1$ and a weakly increasing sequence $c=(c_0,\ldots,c_{n-1})$ of nonnegative integers with $c_j=0$ for $j<k$, let
\[
 W_k(c)=\det_{k\le i,j\le n-1}\left([x^{j+c_j-i}]\psi_i^{(k)}(x)\right),
 \qquad W_n(0)=1.
\]
Then
\[
 W_k(c)=\sum_{c'} w_k^{|c|-|c'|}W_{k+1}(c'),
\]
where $c'$ ranges over weakly increasing sequences with $c'_j=0$ for $j\le k$ and $c_j-c'_j\in\{0,1\}$ for $k\le j\le n-1$.
\end{lemma}

\begin{proof}
Since $\psi_i^{(k)}(x)=(1+w_kx)\psi_i^{(k+1)}(x)$ for $k\le i\le n-1$, multilinearity in the columns of $W_k(c)$ yields
\[
 W_k(c)=\sum_{\epsilon_k,\ldots,\epsilon_{n-1}\in\{0,1\}}
 w_k^{\epsilon_k+\cdots+\epsilon_{n-1}}
 \det_{k\le i,j\le n-1}\left([x^{j+c'_j-i}]\psi_i^{(k+1)}(x)\right),
\]
where $c'_j=c_j-\epsilon_j$ for $j\ge k$ and $c'_j=0$ for $j<k$. We shall show that the determinant in each summand vanishes unless $0=c'_k\le\cdots\le c'_{n-1}$. For $k\le j\le n-2$, if $c'_j>c'_{j+1}$, then $j+c'_j=j+1+c'_{j+1}$ since $c_j\le c_{j+1}$. Thus columns $j$ and $j+1$ coincide. If $c'_k<0$, the first column vanishes. If $0<c'_k\le\cdots\le c'_{n-1}$, the first row vanishes. For $0=c'_k\le\cdots\le c'_{n-1}$, expansion along the first column leaves $W_{k+1}(c')$.
\end{proof}

For fixed $h$, successive applications of Lemma~\ref{lem:column-recurrence} for $k=0,\ldots,n-1$ yield
\[
 W_0(2h)=\sum_{\substack{b\in\mathcal B_n\\c^{(0)}=2h}}\prod_{k=0}^{n-1}w_k^{N_k},
\]
where we have used \eqref{eq:column-lengths} and $N_k=|c^{(k)}|-|c^{(k+1)}|$. We group the arrays $b\in\mathcal B_n$ by $h$. For $0\le k\le n-1$, let $w_k=(-1)^{k+1}z$ if $k\in\{1,2\}$ and $w_k=(-1)^{k+1}$ otherwise. With these weights, the identity in Lemma~\ref{lem:mrr-signed} becomes
\begin{equation}\label{eq:column-sum}
 \Phi_n(z^2)=\sum_{h}(-1)^{|h|}z^{h_1} W_0(2h),
\end{equation}
where $h=(h_0, h_1, \ldots,h_{n-1})$ ranges over all integer sequences satisfying $0=h_0\le\cdots\le h_{n-1}$. Only finitely many terms contribute to \eqref{eq:column-sum}, since the last column of $W_0(2h)$ vanishes whenever $2h_{n-1}>n$.

Let $t=z^2$. For $i,j,k\ge0$, we define
\begin{equation}\label{eq:mrr-matrix}
 X_{ik}=[x^k]\,x^i(1+x)^i(1+tx),\qquad
 Y_{ij}=\sum_{0\le k\le l}X_{ik}X_{jl}.
\end{equation}

For $d\ge1$ and $s\in\{d,d+1\}$, we define the $s\times d$ matrix $Y^{(s)}$ and the column vector $\boldsymbol y$ by
\[
 Y^{(s)}=(Y_{ij})_{0\le i\le s-1,\,0\le j\le d-1},\qquad
 \boldsymbol y=\bigl(2^i(1+t)\bigr)_{0\le i\le d}.
\]

\begin{lemma}\label{lem:mrr-matrix}
For $d\ge1$, we have
\[
 \Phi_{2d+1}(t)=\det Y^{(d)},\qquad
 \Phi_{2d+2}(t)=\det\bigl(Y^{(d+1)}\mid\boldsymbol y\bigr).
\]
\end{lemma}

\begin{proof}
Let $n=2d+1+\eta$ with $\eta\in\{0,1\}$. Recall that $m=d+\eta$ and $\ell=d+m=n-1$ as in \eqref{eq:mell}.

We first express each summand in \eqref{eq:column-sum} as a product of two minors of $X=(X_{ik})_{i,k\ge0}$. With $\psi_i^{(k)}(x)$ as in Lemma~\ref{lem:column-recurrence}, let $\widetilde\psi_1(x)=1-tx^2$ and $\widetilde\psi_i(x)=\psi_i^{(0)}(x)$ for $2\le i\le\ell$. We claim that
\[
 z^{h_1}W_0(2h)=\det_{1\le i,j\le\ell}\left([x^{j+2h_j-i}]\widetilde\psi_i(x)\right).
\]
Since $h_0=0$, expanding $W_0(2h)$ along column $0$ leaves the determinant on the right with $\widetilde\psi_1(x)$ replaced by $\psi_1^{(0)}(x)=(1-x)(1+zx)$. If $h_1=0$, column $1$ is the first unit vector since $\psi_1^{(0)}(0)=\widetilde\psi_1(0)=1$. If $h_1\ge1$, the entries of row $1$ in columns $j\ge2$ vanish since $j+2h_j-1\ge3$. In either case, only the $(1,1)$-entry of row $1$ can contribute, and $z^{h_1}[x^{2h_1}]\psi_1^{(0)}(x)=[x^{2h_1}]\widetilde\psi_1(x)$ since $t=z^2$.

For the weights $w_s$ used in \eqref{eq:column-sum}, we have
\begin{align*}
 \widetilde\psi_{2a+1}(x)&=(1-tx^2)(1-x^2)^a &&(0\le a\le m-1),\\
 \widetilde\psi_{2a+2}(x)&=(1-x)\widetilde\psi_{2a+1}(x) &&(0\le a\le d-1).
\end{align*}
We permute rows and columns simultaneously, listing first the odd indices and then the even indices in increasing order. The upper right block vanishes since $\widetilde\psi_{2a+1}(x)$ is even and $j+2h_j-(2a+1)$ is odd for even $j$. Let
\[
 i_k=k+h_{2k+1}\quad(0\le k\le m-1),\qquad
 j_k=k+h_{2k+2}\quad(0\le k\le d-1).
\]
The entries of the two diagonal blocks are
\begin{align*}
 [x^{2(i_k-a)}]\widetilde\psi_{2a+1}(x)&=(-1)^{i_k-a}X_{a,i_k} &&(0\le a,k\le m-1),\\
 [x^{2(j_k-a)}]\widetilde\psi_{2a+2}(x)&=(-1)^{j_k-a}X_{a,j_k} &&(0\le a,k\le d-1),
\end{align*}
where we use \eqref{eq:mrr-matrix} and the fact that $\widetilde\psi_{2a+1}(x)$ and $\widetilde\psi_{2a+2}(x)$ have the same coefficients of even powers of $x$. The signs extracted from the rows and columns cancel $(-1)^{|h|}$ in \eqref{eq:column-sum}, since $i_k-k=h_{2k+1}$ and $j_k-k=h_{2k+2}$. Thus
\begin{equation}\label{eq:mrr-minors}
 \Phi_n(t)=\sum_{I,J}
 \det(X_{a,i_k})_{0\le a,k\le m-1}
 \det(X_{a,j_k})_{0\le a,k\le d-1},
\end{equation}
where $I=(i_0,\ldots,i_{m-1})$ and $J=(j_0,\ldots,j_{d-1})$ range over strictly increasing sequences of nonnegative integers satisfying $j_{k-1}<i_k\le j_k$ ($0\le k\le m-1$). We use the convention $j_{-1}=-1$. When $m=d+1$, we also set $j_d=\infty$. These inequalities are equivalent to $0\le h_1\le\cdots\le h_\ell$.

To sum over $I$ in \eqref{eq:mrr-minors}, let $\boldsymbol s_l=(\sum_{r=0}^l X_{ar})_{0\le a\le m-1}$. For $m=d+1$, we have $\boldsymbol s_\infty=\boldsymbol y$ since $\sum_{r\ge0}X_{ar}=2^a(1+t)$ by \eqref{eq:mrr-matrix}. For fixed $J$, the $i_k$ vary independently. By multilinearity,
\[
 \sum_I\det(X_{a,i_k})_{0\le a,k\le m-1}
 =\det_{0\le a,k\le m-1}\left(\sum_{r=j_{k-1}+1}^{j_k}X_{ar}\right)
 =\det(\boldsymbol s_{j_0},\ldots,\boldsymbol s_{j_{m-1}}),
\]
where the last equality follows by adding each column to the next from left to right. Since $\det(X_{a,j_k})_{0\le a,k\le d-1}$ is independent of $I$, \eqref{eq:mrr-minors} reduces to
\begin{equation}\label{eq:mrr-single-sum}
 \Phi_n(t)=\sum_J\det(\boldsymbol s_{j_0},\ldots,\boldsymbol s_{j_{m-1}})
 \det(X_{a,j_k})_{0\le a,k\le d-1}.
\end{equation}

We next express $\det Y^{(d)}$ and $\det(Y^{(d+1)}\mid\boldsymbol y)$ as sums over the sequences $J$ in \eqref{eq:mrr-single-sum}. By \eqref{eq:mrr-matrix}, column $b$ of $Y^{(m)}$ is $\sum_{l\ge0}X_{bl}\boldsymbol s_l$. We expand both determinants by multilinearity in their first $d$ columns. For $0\le b\le d-1$, let $l_b$ denote the summation index in column $b$. If $l_a=l_b$ for some $a\ne b$, then columns $a$ and $b$ of the corresponding determinant are both $\boldsymbol s_{l_b}$, so the summand vanishes. We group the remaining terms by the increasing rearrangement $J=(j_0,\ldots,j_{d-1})$ of $(l_0,\ldots,l_{d-1})$.

For fixed $J$, the tuples $(l_0,\ldots,l_{d-1})$ are precisely $(j_{\sigma(0)},\ldots,j_{\sigma(d-1)})$, where $\sigma$ ranges over the set $S_d$ of permutations of $\{0,\ldots,d-1\}$. Reordering the first $d$ columns as $\boldsymbol s_{j_0},\ldots,\boldsymbol s_{j_{d-1}}$ introduces the sign $\operatorname{sgn}(\sigma)$. When $m=d+1$, the last column $\boldsymbol s_{j_d}=\boldsymbol y$ remains fixed. Thus the contribution of $J$ is $\det(\boldsymbol s_{j_0},\ldots,\boldsymbol s_{j_{m-1}})$ times
\[
 \sum_{\sigma\in S_d}\operatorname{sgn}(\sigma)\prod_{b=0}^{d-1}X_{b,j_{\sigma(b)}}
 =\det(X_{a,j_k})_{0\le a,k\le d-1}.
\]
Summing over $J$ for $m=d$ and $m=d+1$, respectively, we obtain
\begin{align}
 \det Y^{(d)}
 &=\sum_J\det(\boldsymbol s_{j_0},\ldots,\boldsymbol s_{j_{d-1}})
 \det(X_{a,j_k})_{0\le a,k\le d-1},\label{eq:mrr-odd-sum}\\
 \det\bigl(Y^{(d+1)}\mid\boldsymbol y\bigr)
 &=\sum_J\det(\boldsymbol s_{j_0},\ldots,\boldsymbol s_{j_{d-1}},\boldsymbol y)
 \det(X_{a,j_k})_{0\le a,k\le d-1}.\label{eq:mrr-even-sum}
\end{align}
For $n=2d+1$, we have $m=d$, so the first identity of the lemma follows by comparing \eqref{eq:mrr-single-sum} with \eqref{eq:mrr-odd-sum}. For $n=2d+2$, we have $m=d+1$ and $\boldsymbol s_{j_d}=\boldsymbol s_\infty=\boldsymbol y$. Comparing \eqref{eq:mrr-single-sum} with \eqref{eq:mrr-even-sum} proves the second identity of the lemma.
\end{proof}

\begin{proof}[Proof of Theorem~\ref{thm:fixed-determinants}]
For $r=1$, we have $\Phi_1(t)=1=\det C_1^{\mathrm o}(t)$. Since $b_{11}\in\{1,2\}$ for $n=2$, we have $\Phi_2(t)=1+t=\det C_1^{\mathrm e}(t)$.

For $r\ge2$, let $d=r-1$ and $K_s=(\delta_{ij}-2\delta_{i+1,j})_{0\le i,j\le s-1}$ for $s=d,d+1$, where $\delta_{ij}$ denotes Kronecker delta. With $\widehat C_0$ and $\widehat C_1$ as in the proof of Lemma~\ref{lem:reduction}, we shall show that
\begin{equation}\label{eq:fixed-blocks}
 Y^{(d)}K_d=t\widehat C_0^T,\qquad
 K_{d+1}^T\bigl(Y^{(d+1)}\mid\boldsymbol y\bigr)
 =\begin{pmatrix}
 *&1+t\\
 -t\widehat C_1&\boldsymbol 0
 \end{pmatrix}.
\end{equation}

By \eqref{eq:mrr-matrix}, $\sum_{k=0}^l X_{ik}=[x^l]\bigl(x^i(1+x)^i(1+tx)/(1-x)\bigr)$. Thus, with $R$ as in \eqref{eq:variables},
\[
 Y_{ij}=\CT_x\frac{x^i(1+x)^i(1+tx)}{1-x}
 x^{-j}(1+x^{-1})^j(1+tx^{-1})=[x^{2j-i+1}]\frac{(1+x)^{i+j}tR(-x)}{1-x},
\]
where $\CT_x$ denotes the constant term in the Laurent expansion at $x=0$.

To prove the first identity in \eqref{eq:fixed-blocks}, let $Y_{i,-1}=0$. For $0\le i,j\le d-1$, we use the identity $1-2x^2/(1+x)=(1-x)(1+2x)/(1+x)$ to write
\[
 (Y^{(d)}K_d)_{ij}=Y_{ij}-2Y_{i,j-1}
 =[x^{2j-i+1}](1+2x)(1+x)^{i+j-1}tR(-x)=t(\widehat C_0)_{ji},
\]
where the second equality also holds for $j=0$ since $2j-i+1\le1$ makes the contribution of $2x^2/(1+x)$ vanish, and the last equality follows from \eqref{eq:entries}.

For the second identity in \eqref{eq:fixed-blocks}, we have $K_{d+1}^T\boldsymbol y=(1+t,0,\ldots,0)^T$. Using $2-x(1+x)=(1-x)(2+x)$, we obtain 
\begin{align*}
 -(K_{d+1}^T Y^{(d+1)})_{i+1,j}
  =2Y_{ij}-Y_{i+1,j}
 &=[x^{2j-i+1}](2+x)(1+x)^{i+j}tR(-x)\\
 &=[x^{2i-j+2}](1+2x)(1+x)^{i+j}tR(-x)=t(\widehat C_1)_{ij},
\end{align*}
for $0\le i,j\le d-1$, where the third equality follows by reversing the coefficients of $(2+x)(1+x)^{i+j}tR(-x)$ and using $x^2R(-x^{-1})=R(-x)$, and the last equality follows from \eqref{eq:entries}. This proves \eqref{eq:fixed-blocks}.

Since $\det K_d=\det K_{d+1}=1$, Lemma~\ref{lem:mrr-matrix} and \eqref{eq:fixed-blocks} yield
\begin{align*}
 \Phi_{2d+1}(t)&=\det\bigl(Y^{(d)}K_d\bigr)
 =t^d\det\widehat C_0=\det C_{d+1}^{\mathrm o}(t),\\
 \Phi_{2d+2}(t)&=\det\bigl(K_{d+1}^T(Y^{(d+1)}\mid\boldsymbol y)\bigr)
 =(-1)^d(1+t)(-t)^d\det\widehat C_1=\det C_{d+1}^{\mathrm e}(t),
\end{align*}
where the factor $(-1)^d(1+t)$ results from expanding $\det\bigl(K_{d+1}^T(Y^{(d+1)}\mid\boldsymbol y)\bigr)$ along its last column, and the last equality in each line follows from the corresponding cofactor expansion in the proof of Lemma~\ref{lem:reduction}.
\end{proof}

\begin{proof}[Proof of Conjecture~\ref{conj:mrr-halfturn}]
By Conjecture~\ref{conj:halfturn} and Theorem~\ref{thm:fixed-determinants}, we have $\Phi_n(t)=H_n(t)$. Hence the reciprocity of $H_n(t)$ yields
\[
 \sum_{b\in\mathcal B_n^\rho}t^{U_1(b)}
 =t^{n-1}\Phi_n(t^{-1})=t^{n-1}H_n(t^{-1})=H_n(t).\qedhere
\]
\end{proof}

\subsection*{Acknowledgements}
This work was partially supported by the National Natural Science Foundation of China (No.~12601634), and the Postdoctoral Fellowship Program and China Postdoctoral Science Foundation (No.~BX20250066).

\subsection*{AI declaration}
The initial proof was generated by ChatGPT (GPT-6 Astra, OpenAI). The author has verified and simplified the argument, rewritten the exposition, and takes full responsibility for the mathematical content of this paper.

\end{document}